\documentclass[11pt, leqno]{article}
\usepackage{amsmath,amssymb,amsthm, epsfig}
\usepackage{hyperref}
\usepackage{color}
\usepackage{ulem}
\usepackage{mathrsfs}
\usepackage{wasysym}
\usepackage{esint}
\usepackage{comment}
\newtheorem{theorem}{Theorem}[section]
\newtheorem{lemma}[theorem]{Lemma}
\newtheorem{proposition}[theorem]{Proposition}

\theoremstyle{definition}

\newtheorem{definition}[theorem]{Definition}

\theoremstyle{remark}
\newtheorem{remark}[theorem]{Remark}
\numberwithin{equation}{section}

\newlength{\hchng}
\newlength{\vchng}
\newcommand{\defeq}{\mathrel{\mathop:}=}
\newcommand{\intav}[1]{\mathchoice {\mathop{\vrule width 6pt height 3 pt depth  -2.5pt
\kern -8pt \intop}\nolimits_{\kern -6pt#1}} {\mathop{\vrule width
5pt height 3  pt depth -2.6pt \kern -6pt \intop}\nolimits_{#1}}
{\mathop{\vrule width 5pt height 3 pt depth -2.6pt \kern -6pt
\intop}\nolimits_{#1}} {\mathop{\vrule width 5pt height 3 pt depth
-2.6pt \kern -6pt \intop}\nolimits_{#1}}}

\title{\bf Schauder-Type Hessian Regularity at Degenerate Points for Fully Nonlinear Elliptic Equations with Oblique Boundary Conditions}
\author{Junior da S. Bessa\footnote{
		Universidade Estadual de Campinas - UNICAMP. Instituto de Matem\'{a}tica, Estat\'{i}stica e Computa\c{c}\~{a}o Cient\'{i}fica - IMECC. Departamento de Matem\'{a}tica. Rua S\'{e}rgio Buarque de Holanda, 651. Campinas - SP, Brazil 13083-859 and 
		Departamento de Qu\'{i}mica. Faculdade de Educa\c{c}\~{a}o de Itapipoca - FACEDI. Universidade Estadual do Cear\'{a} - UECE. Rua da Universidade, s/n$^\circ$. Itapipoca - CE, Brazil 62505-090. 
		\texttt{jbessa@unicamp.br,silva.bessa@uece.br.}
}}

\begin{document}

\maketitle

\begin{abstract}
\noindent In this paper, we derive Schauder-type regularity estimates at degenerate boundary points namely, points where the Hessian vanishes for viscosity solutions of fully nonlinear elliptic equations under oblique boundary conditions. We show that, at these degenerate Hessian points, the regularity requirements on the operator can be weakened by using a geometric approach tailored to the distinctive structure of oblique derivative problems.

\medskip

\noindent \textbf{Keywords:} Schauder-type estimates, Degenerate points, fully nonlinear elliptic equations, oblique boundary data.

\medskip

\noindent \textbf{AMS Subject Classifications:} 35B65, 35D40, 35J25, 35J60.
\end{abstract}

\section{Introduction}

The purpose of this paper is to study Schauder-type regularity at degenerate points for viscosity solutions to the oblique boundary value problem:
\begin{equation}\label{1}
\left\{
\begin{array}{rcl}
F(D^2u(x), x) &=& f(x) \quad \mbox{in} \,\,   \Omega\\
 \beta(x) \cdot Du(x) + \gamma(x) \, u(x)&=& g(x)  \quad \mbox{on} \,\, \Gamma\subset \partial \Omega,
\end{array}
\right.
\end{equation}
where \(\Omega \subset \mathbb{R}^n\) is a bounded domain with smooth boundary \(\partial \Omega\), \(\Gamma\) is a relatively open subset of $\partial \Omega$, $F:\textrm{Sym}(n) \times \Omega \to \mathbb{R}$ is a second-order, fully nonlinear, uniformly elliptic operator (see structural assumption \(\bf (H1)\) below), where $\textrm{Sym}(n)$ denotes the set of $n \times n$ symmetric matrices, and the functions \(f\), \(\beta\), \(\gamma\), and \(g\) satisfy appropriate structural conditions which will be specified in detail later.

Oblique derivative boundary conditions, where derivatives are prescribed in a direction that is neither normal nor tangential to the boundary, introduce subtle geometric and analytic challenges fundamentally different from those in the classical Dirichlet and Neumann problems. Specifically, the boundary operator is given by
$$
\mathcal{B}(\vec{\xi}, r, x) = \beta(x) \cdot \vec{\xi} + \gamma(x) r, \quad (\vec{\xi}, r, x) \in \mathbb{R}^n \times \mathbb{R} \times \Gamma,
$$
so that the boundary condition in \eqref{1} involves differentiating along $\beta$ on $\Gamma \subset \partial \Omega$ together with an absorption term $\gamma(x) r$.

 The term ``oblique'' indicates that differentiation is taken with respect to a direction inclined with respect to the boundary; more precisely, we assume the existence of a constant $\mu_0 > 0$ such that $
\beta \cdot \overrightarrow{\textbf{n}} \geq \mu_0,
$ where $\overrightarrow{\textbf{n}}$ denotes the inward unit normal to $\partial \Omega$, along with the normalization $\|\beta\|_{L^\infty(\Gamma;\mathbb{R}^n)} \leq 1$. This obliqueness condition ensures that the boundary problem is regular in the sense of the Shapiro--Lopatinskii complementing condition (see \cite{MaPaVi}), thereby guaranteeing the well-posedness of \eqref{1}. Moreover, problems involving oblique boundary conditions arise naturally in various areas, ranging from fluid mechanics and stochastic processes (cf.  \cite{EFH, Finn, FinnLuli, Fran,RW}).

Recent years have witnessed substantial progress in the regularity theory for fully nonlinear elliptic equations with oblique boundary conditions, most notably concerning second-order estimates for viscosity solutions. Foundational work by Li and Zhang \cite{LiZhang} (cf. also  \cite{LianZhang} for the Laplacian operator case) established Schauder-type estimates under structural and boundary assumptions, which can be summarized as follows:
\begin{theorem}[{\bf $C^{2,\alpha}$ Regularity — \cite[Theorem 1.3]{LiZhang}}]\label{Schauderlizhang}
Let $F$ be convex, and let $u$ be a viscosity solution of
$$
\begin{cases}
F(D^2u(x)) = f(x) & \text{in } \Omega \\
\beta(x) \cdot Du(x) + \gamma(x) u(x) = g(x) & \text{on } \Gamma \subset \partial \Omega.
\end{cases}
$$
Suppose that $\Gamma \in C^{1,\alpha}$, $\beta, \gamma, g \in C^{1,\alpha}(\overline{\Gamma})$ and $f \in C^{\alpha}(\overline{\Omega})$, where $0 < \alpha < \tilde{\alpha}$ and $0<\tilde{\alpha}<1$ is a constant depending only on $n$, $\lambda$, $\Lambda$ and $\mu_0$. . Then, for any $\Omega^\prime \Subset \Omega \cup \Gamma$, we have $u \in C^{2,\alpha}(\overline{\Omega^\prime})$ and
$$
\|u\|_{C^{2,\alpha}(\overline{\Omega^\prime})} \leq \mathrm{C}\big( \|u\|_{L^{\infty}(\Omega)} + \|f\|_{C^{\alpha}(\overline{\Omega})} + \|g\|_{C^{1,\alpha}(\overline{\Gamma})} + |F(0)| \big),	$$
where the positive constant $\mathrm{C}$ depends only on $n$, $\lambda$, $\Lambda$, $\alpha$, $\mu_0$, $\|\beta\|_{C^{1,\alpha}(\overline{\Gamma})}$, $\|\gamma\|_{C^{1,\alpha}(\overline{\Gamma})}$, $\Omega^\prime$, and $\Omega$.
\end{theorem}

Notably, in the work of Bessa, Ricarte, and Silva, the convexity assumption on the operator $F$ is further relaxed to quasiconvexity, which allows Schauder-type estimates even when classical convexity-based techniques do not apply (see \cite[Theorem 1.2]{BRS}). This fundamental extension greatly expands the potential of second-order regularity theory for fully nonlinear oblique boundary value problems.

For operators with variable coefficients, Bessa, da Silva, and Ricarte, in Theorem 7.2 of \cite{BSR}, extended such Schauder-type estimates, representing a significant advance in the regularity theory for oblique problems beyond the constant-coefficient setting. 

Nevertheless, all these previous developments focus on regularity at generic points. In contrast, the present work is devoted to a refined analysis of the regularity of viscosity solutions to \eqref{1} at special locations—namely, degenerate points, where the Hessian vanishes. More precisely, our attention is directed to the following set:
\[
\mathcal{Z}_{D^{2}u}:=\left\{x_{0}\in\Omega\cup \Gamma:\text{there exists a linear polynomial }P
\text{ such that }
u(x)-P(x)=o(|x-x_{0}|^{2})\right\}.
\]
Observe that this definition is well-suited to the framework of viscosity solutions, since \textit{a priori} the pointwise existence of the Hessian $D^{2}u$ is not guaranteed.Furthermore, if $u$ is a $C^{2}$ function, then the Hessian is defined pointwise and we obtain
\[
\mathcal{Z}_{D^{2}u}=(D^{2}u)^{-1}(\{0\}).
\]
The main novelty of this work lies in establishing optimal regularity precisely at these points, overcoming limitations of previous approaches based on convexity or generic analysis. At these points, one can still expect favorable a priori properties. For illustration, for uniformly elliptic models:
\begin{equation}\label{eqinterior}
F(D^{2}u,x)=f(x)\,\,\text{in}\,\, Q_{1},
\end{equation}
where \(Q_{1}\) is a unit open cube in n-dimensional Euclidean space.  
Under structural hypotheses ensuring $C^{2,\alpha_{F}}$ estimates for constant-coefficient operators, and assuming Hölder regularity in the $L^{n}$ sense for both the oscillation of coefficients and the right-hand side, Teixeira in \cite{ET15} (see also \cite{ET16}) obtains the following improvement at degenerate Hessian points:
\begin{theorem}[{\bf Hessian continuity - \cite[Theorem 1]{ET15}}]\label{TheoremTeixeira}
Let \(u\in C(Q_{1})\) be a viscosity solution to \eqref{eqinterior}, where \(F\) is a uniformly elliptic operator whose coefficients have oscillation, and the source term $f$ are, respectively, $C^{0,\bar{\epsilon}}$ and $C^{0,\gamma}$ continuous at $0$ in the $L^{n}$-sense for some $\bar{\epsilon},\gamma\in (0,1]$ (see structural condition {\bf (H2)} below). Moreover, assume that solutions to the problem $F(D^{2}h,0)=0$ in $Q_{1}$ satisfy 
\[
\|h\|_{C^{2,\alpha_{F}}(Q_{1/2})}\leq \mathrm{C}\|h\|_{L^{\infty}(Q_1)}
\]
for some $\alpha_{F}\in (0,1]$,
and that \(0 \in Z_{D^{2}u}\). Then, \(u\) is
\(C^{2,\min\{\alpha^{-}_{F} ,\gamma\}}\) at the origin, that is, for any \(\beta \in (0, \alpha_{F}) \cap (0, \gamma]\),
\begin{equation*}
|u(x)-(u(0)+Du(0)\cdot x)|\leq \mathrm{C}_{\beta}|x|^{2+\beta}
\end{equation*}
for a constant \(\mathrm{C}_{\beta}>0\) that depends only on $n$, \(\beta\), $\alpha_{F}$, $\gamma$, $\bar{\epsilon}$, \(\|u\|_{L^{\infty}(Q_{1})}\), \(| f(0)|\), $[f]_{n,\gamma}$ and $[F]_{n,\bar{\epsilon}}$.
\end{theorem}

In his approach, Teixeira employed geometric arguments together with an iterative estimation process, noting that at degenerate points the polynomial approximations simplify significantly since all second-order terms vanish. This key insight streamlines the analysis and forms the basis for the optimal regularity achieved at such points.

Therefore, motivated by the discussion above, we establish Schauder estimates for viscosity solutions to equation \eqref{1} at points where the Hessian may degenerate, under assumptions on the data that will be specified shortly.

Although our approach employs approximation devices and geometric arguments developed by Bessa, da Silva and Ricarte for oblique boundary problems with variable coefficients, our contribution extends these techniques to degenerate points, where the Hessian of the solution vanishes. These points are not explicitly addressed in and require a finer analysis due to polynomial simplification and affine structure of the approximations, leading to optimized and novel estimates in this setting.

\subsection{Assumptions and main results}

To state the main results of this article—and throughout the text—we will frequently employ the following notations:
\begin{itemize}
\item[-] Given $x=(x_{1},\ldots,x_{n})\in\mathbb{R}^{n}$, we write $x=(x',x_{n})$, where $x'=(x_{1},\ldots,x_{n-1})$;
\item[-] $\mathbb{R}^{n}_{+}=\{x\in\mathbb{R}^{n}|\, x_{n}>0\}$ is the half-space;
\item [-] For $x\in\mathbb{R}^{n}$ and $r>0$, we denote $\mathrm{B}_{r}(x)=\{y\in\mathbb{R}^{n}|\, |y-x|<r\}$, $\mathrm{B}_{r}=\mathrm{B}_{r}(0)$, $\mathrm{B}_{r}^{+}(x)=\mathrm{B}_{r}(x)\cap\mathbb{R}^{n}_{+}$ and $\mathrm{B}^{+}_{r}=\mathrm{B}_{r}^{+}(0)$;  
\item[-] For $x\in\mathbb{R}^{n}$ and $r>0$, we define the flat boundary of the half-ball $\mathrm{B}^{+}_{r}(x)$, by the set $\mathrm{T}_{r}(x)=\mathrm{B}_{r}(x)\cap\partial\mathbb{R}^{n}_{+}$.
\end{itemize} 
 Additionally,  we consider the function 
\[
\Psi(x,x_{0})=\Psi_F(x,x_{0}) \defeq\sup_{\mathrm{M} \in \text{Sym}(n)\setminus\{0\}} \frac{|F(\mathrm{M},x) - F(\mathrm{M},0)|}{ \|\mathrm{M}\|},
\]
which quantifies the oscillation of \( F \) in the variables \(x\) near the $x_0$ (i.e., the oscillation of the coefficients). Moreover, by simplicity of notation, we will write $\Psi_{F}(x)$ to denote the oscillation around the origin.

\medskip

Throughout this manuscript, we assume the following structural assumptions:
\begin{enumerate}
\item [\bf(H1)]\label{HypA1} ({\bf Ellipticity}) We assume that $F \in C^0(\text{Sym}(n), \Omega)$. Moreover, there are constants $0 < \lambda \le \Lambda$ such that
\begin{equation*}
\mathcal{M}^{-}_{\lambda,\Lambda}(\mathrm{M}-\mathrm{N})  \le F(\mathrm{M},x)-F(\mathrm{N},x) \le \mathcal{M}^{+}_{\lambda, \Lambda}(\mathrm{M}-\mathrm{N})
\end{equation*}
for any $x \in \Omega$ and $\mathrm{M}, \mathrm{N} \in \textrm{Sym}(n)$.
Here,
\begin{equation*}
\mathcal{M}^{+}_{\lambda,\Lambda}(\mathrm{X}) \defeq  \Lambda \sum_{\sigma_{i}(\mathrm{X}) >0} \sigma_{i}(\mathrm{X}) +\lambda \sum_{\sigma_{i}(\mathrm{X}) <0} \sigma_{i}(\mathrm{X})
\end{equation*}
and
\begin{equation*}
 \mathcal{M}^{-}_{\lambda,\Lambda}(\mathrm{X}) \defeq \Lambda \sum_{\sigma_{i}(\mathrm{X}) <0} \sigma_{i}(\mathrm{X}) + \lambda \sum_{\sigma_{i}(\mathrm{X}) >  0} \sigma_{i}(\mathrm{X}),
\end{equation*}
are the \textit{Pucci's extremal operators} and $\sigma_{i}(\mathrm{X})$ ($1\leq i\leq n$) denote the eigenvalues of $\mathrm{X}$. For normalization reasons, we shall always assume: $ F(0, x) = 0 \quad \text{for all} \,\,\, x \in \Omega,$ which is not restrictive, because one can reduce the problem in order to check it.
\item[\bf(H2)] ({\bf Hölder regularity in the \(L^{n}\)- sense})
We assume that $f \in C^{0}(\mathrm{B}^{+}_{1}\cup\mathrm{T}_{1})$ and there exist  constants \(\alpha^{'},\theta\in(0,1]\) and \(\mathrm{C}_{f},\mathrm{C}_{F}>0\) such that
\begin{equation}\label{condf}
\left(\intav{\mathrm{B}^{+}_{r}}|f(x)|^{n}dx\right)^{\frac{1}{n}}\leq Cr^{\theta}
\end{equation}
and
\begin{equation}\label{condoscF}
\left(\intav{\mathrm{B}^{+}_{r}}|\Psi_{F}(x)|^{n}dx\right)^{\frac{1}{n}}\leq Cr^{\alpha^{'}}.
\end{equation}
\item[\bf(H3)] ({\bf Regularity of the boundary data}) \, The boundary data satisfy  $\gamma,g \in C^{1,\alpha}(\overline{\mathrm{T}_{1}})$ for some \(\alpha\in (0,1]\) and $\beta \in C^{1,\alpha}(\overline{\mathrm{T}_{1}}; \mathbb{R}^n)$.

\item[\bf (H4)] ({\bf Hölder estimates for constant coefficients}) Given \(x_{0}\in\mathrm{B}^{+}_{1}\) and \(g_{0}\in C^{1,\alpha}(\overline{\mathrm{T}_{1}})\), we assume that solutions to
$$
\left\{
\begin{array}{rcl}
F(D^2h,x_{0}) &=& 0 \quad \mbox{in} \,\,   \mathrm{B}^{+}_{1}\\
\mathcal{B}(Dh,h,x)&=& g_{0}(x)  \quad \mbox{on} \,\,  \mathrm{T}_{1}
\end{array}
\right.
$$
belong to \(C^{2,\alpha}(\overline{\mathrm{B}^{+}_{\frac{1}{2}}})\) and
\[
\|h\|_{C^{2,\alpha}(\overline{\mathrm{B}^{+}_{\frac{1}{2}}})}\leq\mathrm{C}_{0}(\|h\|_{L^{\infty}(\mathrm{B}^{+}_{1})}+\|g_{0}\|_{C^{1,\alpha}(\overline{\mathrm{T}_{1}})})
\]
for a universal constant \(\mathrm{C}_{0}>0\).
\end{enumerate}

\begin{remark}
On the previous structural conditions:
\begin{itemize}
\item[i.] An operator fulfilling $\text{\bf (H1)}$ will be referred to as a {\bf $(\lambda, \Lambda)$-elliptic operator}. Moreover, the set of operators \(F\) satisfying \(\bf (H1)\) and \(\bf (H4)\) will be denoted by \(\mathbb{E}\).
\item[ii.] As examples of operators satisfying condition {\bf (H4)}, we can mention convex operators (see Theorem \ref{Schauderlizhang}) and quasi-convex operators (see \cite[Theorem 1.2]{BRS}).
\item[iii.] In the condition, we have that the coefficients and the source are Hölder continuous in \(L^{n}\)-sense. For the sake of simplicity, we adopt the following notation:
\[
[f]_{n,\theta}=\inf\left\{C\in (0,\infty): \eqref{condf} \text{ holds}\right\} \ \ \text{and} \ \  
[F]_{n,\alpha^{'}}=\inf\left\{C\in (0,\infty): \eqref{condoscF} \text{ holds}\right\}
\]
\end{itemize}
\end{remark}

Before stating our main results, we first describe the regularity behavior at points where the Hessian degenerates. In particular, the following theorem provides Hölder continuity estimates in such degenerate points.
\begin{theorem}\label{Holderoptimalgradientestimate}
Let $u$ be a viscosity solution to problem
\begin{equation*}
\left \{
\begin{array}{rcrcl}
F(D^2 u,x) & = & f(x) & \text{in} & \mathrm{B}_{1}^{+}\\
\mathcal{B}(Du,u,x)& = & g(x) & \text{on} & \mathrm{T}_{1}.\\
\end{array}
\right.
\end{equation*}
Assume the structural conditions \(\bf (H1)-(H4)\) and \(0\in \mathcal{Z}_{D^{2}u}\). Then, \(u\in C^{2,\nu}\) at the origin \(0\) where \(\nu=\min\left\{\alpha^{-},\theta\right\}\). Specifically, for any \(\sigma\in(0,\alpha)\cap (0,\theta]\) we have
\begin{eqnarray*}
|u(x)-[u(0)+Du(0)\cdot x]|\leq\mathrm{C}\left(\|u\|_{L^{\infty}(\mathrm{B}^{+}_{1})}+[f]_{n,\theta}+\|g\|_{C^{1,\alpha}(\overline{\mathrm{T}_{1}})}\right)|x|^{2+\sigma},
\end{eqnarray*}
where $\mathrm{C}>0$ depends only on $n$, $\lambda$, $\Lambda$, $\mu_{0}$, $\theta$, $\alpha$, $\alpha^{\prime}$, $\| \beta\|_{C^{1,\alpha}(\overline{\mathrm{T}_{1}})}$ and $\|\gamma\|_{C^{1,\alpha}( \overline{\mathrm{T}_{1}})}$.
\end{theorem}

It follows from these boundary estimates, together with the interior estimates at critical points of the gradient established by Teixeira in \cite[Theorem 1]{ET15}, that the Hessian enjoys Hölder regularity on this set.
\begin{theorem}
Assume the structural conditions \(\bf (H1)-(H4)\). Let $u$ be a viscosity solution to problem
\begin{equation*}
\left \{
\begin{array}{rcrcl}
F(D^2 u,x) & = & f(x) & \text{in} & \mathrm{B}_{1}^{+}\\
\mathcal{B}(Du,u,x)& = & g(x) & \text{on} & \mathrm{T}_{1},\\
\end{array}
\right.
\end{equation*}
where $f\in C^{0,\theta}$ in \(L^{n}\)-sense in \(x\), for all \(x\in \overline{\mathrm{B}_{1/2}}\). Then, \(u\in C^{2,\nu}\) for any \(x_{0}\in \mathcal{Z}_{D^{2}u}\cap \overline{\mathrm{B}_{1/2}}\) where \(\nu=\min\left\{\alpha^{-},\theta\right\}\). Specifically, for any \(\sigma\in(0,\alpha)\cap (0,\theta]\) we have
\begin{eqnarray*}
|u(x)-[u(x_{0})+Du(x_{0})\cdot (x-x_{0})]|\leq\mathrm{C}\cdot\mathcal{D}|x-x_{0}|^{2+\sigma}.
\end{eqnarray*}
Here,
\[
\mathcal{D}=\|u\|_{L^{\infty}(\mathrm{B}^{+}_{1})}+\sup_{x_{0}\in \overline{\mathrm{B}^{+}_{1/2}}}[f]_{n,\theta,x_{0}}+\|g\|_{C^{1,\alpha}(\overline{\mathrm{T}_{1}})}
\]
and $\mathrm{C}>0$ depends only on $n$, $\lambda$, $\Lambda$, $\mu_{0}$, $\theta$, $\alpha$, $\alpha^{\prime}$, $\| \beta\|_{C^{1,\alpha}(\overline{\mathrm{T}_{1}})}$ and $\|\gamma\|_{C^{1,\alpha}( \overline{\mathrm{T}_{1}})}$.
\end{theorem}

It is worth emphasizing that our results, in a certain sense, extend Theorems \ref{Schauderlizhang} and \ref{TheoremTeixeira} as well as the works \cite{BRS,BSR,ET16} to models of non-variational nature. Moreover, in some respects, we further advance the theory in connection with \cite{BKO,LianZhang,N25,ET18}.

\subsection*{Motivations: A brief study about degenerate/singular points}

Regularity results for fully nonlinear elliptic models have been extensively explored in recent years. In particular, the analysis at degenerate (or critical) points has drawn considerable attention. Besides the work of Teixeira \cite{ET15}, we highlight the contribution of Araújo, Ricarte, and Teixeira (\cite{ART15}), in which the authors considered degenerate models of the form:
\begin{equation}\label{degART}
\mathcal{H}(x,\nabla u)F(x,D^{2}u)=f(x),\, x\in\Omega\subset\mathbb{R}^{n},
\end{equation} 
where \(\Omega\) is a bounded domain, \(f\) is a bounded continuous function, and $\mathcal{H}:\Omega\times \mathbb{R}^{n}$ satisfies the following degeneracy law:
\begin{equation*}
\lambda|\vec{p}|^{\gamma}\leq \mathcal{H}(x,\vec{p})\leq \Lambda|\vec{p}|^{\gamma},
\end{equation*}
for some \(\gamma>0\). The authors not only established $C^{1,\alpha}$-type estimates for viscosity solutions to \eqref{degART} when $\Omega=\mathrm{B}_{1}$, but also proved several geometric properties of the solutions at points where the gradient degenerates, that is, in the set $\mathcal{Z}_{\nabla u} = (\nabla u)^{-1}(\{0\})$. Specifically, at points $x_0 \in \mathcal{Z}_{\nabla u} \cap \Omega'$ ($\Omega'\subset\subset\Omega$) and under the  assumption $0<\inf_{\Omega} f$, viscosity solutions to \eqref{degART} exhibit the following behavior:
\[
c_{1}r^{\frac{2+\gamma}{1+\gamma}}\leq \sup_{x\in \mathrm{B}_{r}(x_{0})}(u(x)-u(x_{0}))\leq c_{2}r^{\frac{2+\gamma}{1+\gamma}},
\]
for any \(0<r<\operatorname*{dist}(\Omega',\partial\Omega)\), where $c_{1},c_{2}>0$ are constants that depend only on universal parameters. In this context, the degeneracy at the point is a crucial feature that enables the derivation of such properties.

Da Silva and Ricarte in \cite{SR20} extended such results to models with a double degeneracy law:
$$
(|Du|^{p} + a(x)|Du|^{q})F(D^{2}u,x) = f(x,u), \quad x \in \Omega \subset \mathbb{R}^{n},
$$
In addition to establishing optimal $ C^{1,\alpha} $ estimates, the authors proved non-degeneracy of solutions along the degenerate set and concluded that the non-coincidence set $\{ u > 0 \}$ has uniform positive density and is porous, among other applications. For these types of operators, the singularly perturbed problem was studied in \cite{ART17} (degenerate models) and \cite{BS25} (doubly degenerate models) and \cite{SJR21} for degenerate models with the Hamiltonian terms.

Finally, regarding higher-order estimates, Nascimento in \cite{N25} studied the model \eqref{degART} under the same degeneracy condition, assuming additionally that the source term $ f $ is more regular, namely $\theta$-Hölder continuous at the origin. The author proved that if $0$ is a local extremum of $u$ and $u$ solves \eqref{degART} in the viscosity sense, then $u$ is twice differentiable at the origin and
$$
|u(x)-u(0)| \leq C|x|^{2+\varepsilon}, \quad x \in B_{1/8},
$$
where $\varepsilon = \frac{\theta - \gamma}{1 + \gamma}$. In other words, $ u \in C^{2,\varepsilon} $ at the origin, with $$ Du(0) = 0 $$ and $ D^2u(0)=0 $. The technique used fundamentally hinges on the property of the point being a local extremum, which ensures that the polynomial approximation lacks higher-order terms in the iterative process.

In all the works cited above, the specific character of the point was instrumental in deriving sharper analytic and geometric properties for solutions to the respective models.

\subsection*{On the Main Difficulties and Approach to the Results}

Compared to the interior regularity theory for elliptic models, problems involving oblique boundary conditions exhibit unique and intricate challenges due to the hybrid nature of the system, wherein differential equations of different orders interact. The obliqueness introduces a genuinely coupled system, intertwining tangential and normal behaviors at the boundary in a manner that is both subtle and technically delicate.

The principal obstacles in attaining higher-order regularity for this class of problems stem from the need to synchronize the analytic and geometric properties of the second-order interior equation with those of the first-order oblique boundary operator. This interplay renders polynomial approximations particularly nuanced: for equations of the form \eqref{1}, understanding and controlling their behavior at the boundary is essential. Moreover, effectively managing the boundary data in concert with the interior model is crucial, as these components communicate in ways that fundamentally influence the attainable regularity—illuminating new connections within the Schauder estimate framework.

Our strategy utilizes tangential geometric analysis and is anchored in three main steps:

\begin{itemize}
	\item[\checkmark] \textbf{Approximation:} Under smallness conditions on the source term and oscillations of the coefficients, we establish (see Lemma~\ref{approx}) that, at points of Hessian degeneracy, solutions to \eqref{1} closely approximate homogeneous profiles with vanishing Hessian.
	\item[\checkmark] \textbf{Affine profile approximation:} Building on this, we achieve (via Proposition~\ref{compIII}) approximation by affine functions at a decay rate of $2+\bar{\alpha}$ (for any $\bar{\alpha}\in(0,\alpha)$  where $\alpha$ denotes the Hölder exponent of the boundary data), along with key insights regarding the behavior on flat boundary portions.
	\item[\checkmark] \textbf{Geometric iteration:} The final step consists of a geometric reduction scheme paired with iterative arguments, constructing a sequence of affine profiles that converge at the optimal geometric rate $\rho^{j(2+\sigma)}$ for $j\in\mathbb{N}$, culminating in the desired regularity.
\end{itemize}

The remainder of the paper is organized as follows. Section~\ref{Section2} presents some definitions and preliminary tools concerning problems with oblique boundary conditions. In Section~\ref{Section3}, we develop the approximation method via compactness arguments and tangential geometric analysis. Finally, Section~\ref{Section4} focuses on affine profile approximations and presents a complete proof of Theorem~\ref{Holderoptimalgradientestimate}.

\section{Preliminaries}\label{Section2}

We start this section by recalling some essential properties of viscosity solutions to problem \eqref{1}. We begin by presenting the definition of viscosity solutions.

\begin{definition}[{\bf Viscosity Solution}]
Let $F$ be continuous in all variables, and assume $f \in C^0(\Omega \cup \Gamma)$. A function $u \in C^0(\Omega \cup \Gamma)$ is said to be a viscosity subsolution (supersolution) of \eqref{1} if For all $\phi \in C^2(\Omega \cup \Gamma)$ that touches $u$ from above (below) at $x_0 \in \Omega \cup \Gamma$, we have:
\begin{enumerate}
\item[a)]\(
F(D^2 \phi(x_0), x_0) \ge f(x_0) \ (\text{resp. } F(D^2 \phi(x_0), x_0) \le f(x_0)),
\)
when $x_0 \in \Omega$;    
\item[b)] \(\beta(x_{0})\cdot D\phi(x_0)+\gamma(x_{0})\phi(x_0)\ge g(x_0),\ (\text{resp. } \beta(x_{0})\cdot D\phi(x_0)+\gamma(x_{0})\phi(x_0)\le g(x_0))\), when $x_0 \in \Gamma$.
\end{enumerate}
We say that \(u\) is a viscosity solution of the problem \eqref{1} if it is both a subsolution and a supersolution in viscosity sense. 
\end{definition}
\begin{remark}
For more details on viscosity solutions, we refer the reader to the following works \cite{CC, CCKS, LiZhang, Lieberman}.
\end{remark}

For the next preliminary result, we need to introduce the fundamental class of viscosity solutions for elliptic equations (cf. \cite{CC}).
\begin{definition}\label{FundClass}
We define the class $\underline{\mathcal{S}}\left(\lambda,\Lambda, f\right)$ and $\overline{\mathcal{S}}\left(\lambda,\Lambda, f\right)$ to be the set of all continuous functions $u: \Omega \to \mathbb{R}$ satisfying
$$
 \displaystyle \mathcal{M}^{+}_{\lambda,\Lambda}(D^{2}u) \ge f(x) \quad \text{in} \quad \Omega \quad (\text{resp.}\quad  \mathcal{M}^{-}_{\lambda,\Lambda}(D^{2}u) \le f(x))
$$
in the viscosity sense. Thus, we define
	$$
	\mathcal{S}\left(\lambda, \Lambda, f\right) \defeq  \overline{\mathcal{S}}\left(\lambda, \Lambda,f\right) \cap \underline{\mathcal{S}}\left(\lambda, \Lambda, f\right)\,\,\text{and}\,\,
	\mathcal{S}^{\star}\left(\lambda, \Lambda, f\right) \defeq  \overline{\mathcal{S}}\left(\lambda, \Lambda,|f|\right) \cap \underline{\mathcal{S}}\left(\lambda, \Lambda, -|f|\right).
	$$
\end{definition}
The following result establishes Hölder regularity for the class of elliptic problems with oblique boundary conditions. The proof can be found in \cite[Theorem 1.1]{LiZhang}.

\begin{theorem}[{\bf $C^{0, \alpha^{\prime}}$ regularity}]\label{Holder_Est} Let $u \in C^0(\Omega\cup\Gamma)$ be satisfying
$$
\left\{
\begin{array}{rcl}
  u \in \mathcal{S}(\lambda, \Lambda, f) & \text{in} & \Omega \\
  \mathcal{B}(Du,u,x)= g(x)& \text{on} & \Gamma
\end{array}
\right.
$$
Then, for any $\Omega^{\prime} \subset\subset \Omega \cup \Gamma$, $u \in C^{0, \alpha^{\prime}}(\overline{\Omega^{\prime}})$ and
$$
\|u\|_{C^{0, \alpha^{\prime}}(\overline{\Omega^{\prime}})} \le \mathrm{C}(n, \lambda,\Lambda, \mu_0, \|\gamma\|_{L^{\infty}(\Gamma)}, \Omega^{\prime}, \Omega)\left(\|u\|_{L^{\infty}(\Omega)}+ \|f\|_{L^n(\Omega)}+\|g\|_{L^{\infty}(\Gamma)}\right)
$$
where $\alpha^{\prime} \in (0, 1)$ depends on $n, \lambda,\Lambda$ and $\mu_0$.
\end{theorem}

We conclude this part with a stability tool for the oblique problem \eqref{1}.

\begin{lemma}[{\bf Stability Lemma}]\label{Stability}
Let $F, F_k$ be $(\lambda, \Lambda)-$elliptic operators. Assume $f \in L^{p}(\Omega)$, $f_k \in L^p(\Omega)$ ($p\geq n$) and that $u_k \in C^0(\Omega\cup \Gamma)$ are viscosity sub-solutions (resp. super-solutions) of
\begin{equation*}
\left \{
\begin{array}{rcrcl}
F_k(D^2 u_k,x) & = & f_k(x) & \text{in} & \Omega\\
\beta\cdot Du_{k}+\gamma_{k}u_{k} & = & g_{k}(x) & \text{on} & \Gamma,\\
\end{array}
\right.
\end{equation*}
Suppose that $u_k \to u$ locally uniformly in $\Omega\cup \Gamma$, \(\gamma_{k}\to \gamma\) and \(g_{k}\to g\) locally uniformly in \(\Gamma\) and that for $\mathrm{B}_r(x_0) \subset \Omega$ and $\varphi \in C^{2}(\mathrm{B}_r(x_0))$ we have
\begin{equation*}
\|(\psi-\psi_k)^+\|_{L^p(\mathrm{B}_r(x_0))} \to 0 \quad \left(\textrm{resp.} \,\,\, \|(\psi-\psi_k)^-\|_{L^p(\mathrm{B}_r(x_0))} \to 0 \right),
\end{equation*}
where $\psi(x) \defeq F(D^2 \varphi,x)-f(x)$ and $\psi_k(x) =  F_k(D^2 \varphi,x)-f_k(x)$.  Then, $u$ is a viscosity sub-solution (resp. super-solution) of
\begin{equation*}
\left \{
\begin{array}{rcrcl}
F(D^2 u,x) & = & f(x) & \text{in} & \Omega\\
\beta\cdot Du+\gamma u& = & g(x) & \text{on} & \Gamma,\\
\end{array}
\right.
\end{equation*}
\end{lemma}
\begin{proof}
We have by \cite[Theorem 3.8]{CCKS} that \( u \) is a solution of \( F(D^{2}u, x) = f(x) \) in \( \Omega \) and by \cite[Proposition 2.1]{LiZhang}, we see that \( u \) satisfies the oblique equation \( \beta \cdot Du + \gamma u = g \) on \( \Gamma \).
\end{proof}
\section{Approximation device in geometric tangential analysis}\label{Section3}

In this part, we present the key result to access the regularity at critical points of the gradient of solutions to problem \eqref{1}. Precisely, the following result tells us that, under smallness conditions on the source term in the Hölder seminorm sense within the $L^{n}$ spaces, and small oscillations of the coefficients of the governing operator, we can approximate solutions to problem \eqref{1} by a problem with constant coefficients, where points at which the Hessian of the solution degenerates are critical points of the gradient of the solution to the tangential equation.

\begin{lemma}\label{approx}
Let $u$ be a normalized\footnote{A normalized solution means that $\|u\|_{L^{\infty}(\mathrm{B}^{+}_1)}\leq 1$.} viscosity solution of $\eqref{1}$ with \(f(0)=0\) and $g\in C^{0,\alpha_{1}}(\mathrm{T}_{1})$, for some fixed $\alpha_{1} \in (0, 1]$ with $\|g\|_{C^{0,\alpha_{1}}(\overline{\mathrm{T}_{1}})}\leq \mathrm{C}_{1}$ for $\mathrm{C}_{1}>0$. Assume that $0\in \mathcal{Z}_{D^{2}u}$ and the structural conditions \(\bf (H1)-(H4)\) hold. Given $\epsilon>0$, there exists $\eta>0$ depending only on $\epsilon$, $\mu_{0}$, $n$, $\lambda$, $\Lambda$, $\mathrm{C}_{0}$, $\alpha_{1}$, $\alpha$, $\alpha^{'}$, $\mathrm{C}_{1}$, $\|\beta\|_{C^{1,\alpha}(\overline{\mathrm{T}_{1}})}$ and $\|\gamma\|_{C^{1,\alpha}(\overline{\mathrm{T}_{1}})}$ such that if
\begin{eqnarray*}
\max\left\{[F]_{n,\alpha^{\prime}}, [f]_{n,\theta}\right\}\leq \eta
\end{eqnarray*}
then we can find a function $\mathfrak{h}$ viscosity solution of
\begin{eqnarray*}
\left\{
\begin{array}{rclcl}
\mathscr{G}(D^{2}\mathfrak{h})=0 &\mbox{in}& \mathrm{B}^{+}_{\frac{7}{8}} \\
\mathcal{B}(D\mathfrak{h},\mathfrak{h},x)=g(x) &\mbox{on}& \mathrm{T}_{\frac{7}{8}}\\
\mathfrak{h}(x)= u(x) &\mbox{on}& \partial \mathrm{B}^{+}_{\frac{7}{8}}\setminus \mathrm{T}_{\frac{7}{8}}
\end{array}
\right.
\end{eqnarray*}
with \(D^{2}\mathfrak{h}(0)=0\), where \(\mathscr{G}:\operatorname{Sym}(n)\to \mathbb{R}\) is an operator in \(\mathbb{E}\) and
\begin{eqnarray*}
\sup_{\mathrm{B}^{+}_{\frac{7}{8}}}|u-\mathfrak{h}|\leq \epsilon.
\end{eqnarray*}
\end{lemma}
\begin{proof}
We will prove this result by a \textit{reductio ad absurdum} argument. More precisely, we assume, for the sake of contradiction, that there exists $\epsilon_{0} > 0$ such that the statement of the lemma does not hold. Thus, we could find sequences of functions $(F_{j})_{j\in\mathbb{N}}$, $(f_{j})_{j\in\mathbb{N}}$, $(u_{j})_{j\in\mathbb{N}}$ and $(g_{j})_{j\in\mathbb{N}}$ such that $u_{j}$ is a viscosity solution of
$$
\left\{
\begin{array}{rclcl}
F_{j}(D^{2}u_{j},x) & = & f_{j}(x) &\mbox{in}& \mathrm{B}^{+}_{1} \\
\mathcal{B}(Du_{j},u_{j},x)& = & g_{j}(x) &\mbox{on}& \mathrm{T}_{1},
\end{array}
\right.
$$
where \(0\in \mathcal{Z}_{D^{2}u_{j}}\), \(f_{j}(0)=0\), $\|g_{j}\|_{C^{0,\alpha^{\prime}}(\overline{\mathrm{T}_{1}})}\leq \mathrm{C}_{1}$ and
$$
\max\left\{[F_{j}]_{n,\alpha^{\prime}}, [f_{j}]_{n,\theta}\right\}\leq \frac{1}{j}
$$
however,
\begin{eqnarray}\label{4.2}
\inf_{\mathfrak{h}\in \mathbb{H}}\sup_{\mathrm{B}^{+}_{\frac{7}{8}}}|u_{j}-\mathfrak{h}|\geq \epsilon_{0},\forall j\in\mathbb{N},
\end{eqnarray}
where 
\begin{eqnarray*}
\mathbb{H}=\{\mathfrak{h}|\mathfrak{h}\text{ is a solution to } \eqref{1} \text{ for some }F \text{ satisfying (H1) and (H4)} \text{ and } 0\in \mathrm{Z}_{D^{2}\mathfrak{h}}\}.
\end{eqnarray*}
The H\"{o}lder estimates (Theorem \ref{Holder_Est}) implies that there exists $\hat{\alpha}\in(0,1)$ depending only on $n$,$\lambda$, $\Lambda$ and $\mu_{0}$ such that $u\in C^{0,\hat{\alpha}}\left(\overline{\mathrm{B}^{+}_{\frac{8}{9}}}\right)$, and the following estimate holds
\begin{eqnarray}\label{4.4}	\|u_{j}\|_{C^{0,\hat{\alpha}}\left(\overline{\mathrm{B}^{+}_{\frac{8}{9}}}\right)} &\leq& \mathrm{C}(n,\lambda,\Lambda,\mu_{0},\|\gamma\|_{L^{\infty}(\mathrm{T}_{1})}) (\|u_{j}\|_{L^{\infty}(\mathrm{B}^{+}_{1})}+\|f_{j}\|_{L^{n}(\mathrm{B}^{+}_{1})}+\|g_{j}\|_{L^{\infty}(\mathrm{T}_{1})} )\nonumber\\
&\leq&\mathrm{C}(1+|\mathrm{B}^{+}_{1}|^{\frac{1}{n}}[f_{j}]_{n,\theta}+\|g_{j}\|_{L^{\infty}(\mathrm{T}_{1} )}),\nonumber\\
&\leq&\mathrm{C}(n,\lambda,\Lambda,\mu_{0},\|\gamma\|_{L^{\infty} (\mathrm{T}_{1})}).
\end{eqnarray}
Hence, the sequence $(u_{j})_{j\in\mathbb{N}}$ is uniformly bounded in $C^{0,\hat{\alpha}}\left(\overline{\mathrm{B}^{+} _{\frac{8}{9}}}\right)$. Thus, such a sequence is equicontinuous and equibounded. Similarly, we also reach the same conclusion for the sequence  $(g_{j})_{j\in\mathbb{N}}$ and since the sequence of operators $(F_{j})_{j\in\mathbb{N}}$ is $(\lambda,\Lambda)$-elliptic, it follows that the sequence $(F_{j})_{j \in \mathbb{N}}$ is equicontinuous and equibounded on compact sets of $\mbox{Sym}(n)\times \mathrm{B}^{+}_{1}$. Thus, from the Ascoli-Arzelà compactness criterium, we obtain subsequences of functions $(u_{j_{k}})_{k\in\mathbb{N}}$ and $(g_{j_{k}})_{ k\in\mathbb{N}}$ and operators $(F_{j_{k}})_{k\in\mathbb{N}}$ such that
$$
u_{j_{k}}\to u_{0} \quad  \text{in} \quad L^{\infty}\left(\overline{\mathrm{B}^{+}_{\frac{7}{8}}}\right) \quad \text{and} \quad g_{j_{k} }\to g_{0} \quad  \text{in} \quad L^{\infty}(\overline{\mathrm{T}_{\frac{7}{8}}})
$$
uniformly, and $F_{j_{k}}(\cdot,\cdot)\to F_{0}(\cdot,\cdot)$ uniformly on compact sets of $\mbox{Sym}(n)\times \mathrm{B}^{+}_{1}$, where $F_{0}$ is a $(\lambda,\Lambda)$-elliptic operator. However, the condition \([F_{j_{k}}]_{n,\alpha^{\prime}}\to 0\) implies that \(F_{0}\) has constant coefficients, i. e., \(F_{0}=F_{0}(\cdot)\). Furthermore, for every $\varphi\in C^{2}(\mathrm{B}_{r}(x_{0}))$ to $\mathrm{B}_{r}(x_{0})\subset \mathrm{B}^{+}_{\frac {7}{8}}$ we get

\begin{eqnarray*}
|F_{j_{k}}(D^{2}\varphi(x),x)-f_{j_{k}}(x)-F_{0}(D^{2}\varphi(x) )|&\leq&|F_{j_{k}}(D^{2}\varphi(x),x)-F_{j_{k}}(D^{2}\varphi(x),0 )|+\\
&+&|f_{j_{k}}(x)|+\\
&+&|F_{j_{k}}(D^{2}\varphi(x),0)-F_{0}(D^{2}\varphi(x))|\\
&\leq&(1+\|D^{2}\varphi(x)\|)|\Psi_{F_{j_{k}}}(x)|+|f_{j_{k}}(x)|+\\
&+&|F_{j_{k}}(D^{2}\varphi(x),0)-F_{0}(D^{2}\varphi(x))|,
\end{eqnarray*}
where, by the assumptions on $\Psi_{j_{k}}$ and $f_{j_{k}}$, it follows that
\begin{eqnarray*}
\lim_{j\to \infty}\|F_{j_{k}}(D^{2}\varphi(\cdot),\cdot)-f_{j_{k}}(\cdot)-F_{0}(D^{2}\varphi(\cdot))\|_{L^{n}(\mathrm{B}_{r}(x_{0}))}=0.
\end{eqnarray*}
Therefore, by the Stability Lemma \ref{Stability} we may conclude that $u_{\infty}$ is a viscosity solution of
\begin{eqnarray*}
\left\{
\begin{array}{rclcl}
F_{0}(D^{2}u_{0})=0 &\mbox{in}& \mathrm{B}^{+}_{\frac{7}{8}} \\
\mathcal{B}(Du_{0},u_{0},x)=g_{0} &\mbox{on}& \mathrm{T}_{\frac{7}{8}}.
\end{array}
\right.
\end{eqnarray*}
Now, by the boundary  $C^{2,\alpha}$ regularity for  $u_{j}$ \text{(see Theorem 1.1)} and the assumption $0\in\mathcal{Z}_{D^{2}u_{j}}$, there exists $\check{\alpha}>0$ and a sequence of linear polynomials $P_{j}$ such that
\begin{equation}\label{3.3}
|u_{j}(x)-P_{j}(x)|\le \mathrm{C}|x|^{2+\check{\alpha}}, \qquad \forall\,x\in \mathrm{B}^{+}_{7/8},
\end{equation}
and
\[
\|P_{j}\|\le \mathrm{C},
\]
where $\mathrm{C}$ is independent of $j$. Let $j\to\infty$ in \eqref{3.3}. Then there exists a linear polynomial $P_{0}$ such that
\[
|u_{0}(x)-P_{0}(x)|\le\mathrm{C}|x|^{2+\check{\alpha}}, \qquad
\forall\,x\in \mathrm{B}^{+}_{7/8}.
\]
That is,
\[
0\in\mathcal{Z}_{D^{2}u_{0}}.
\]
As $u_{j_{k}}\to u_{0}$ in $\overline{\mathrm{B}^{+}_{\frac{7}{8}}}$ uniformly, we reach a contradiction to the condition \eqref{4.2} for $k$ large enough, thereby completing the proof.
\end{proof}

\section{Affine profile approximation}\label{Section4}

In what follows, with the approximation tool developed above, at points where the degeneracy of the Hessian occurs, one expects that $C^{2,\nu}$ - type estimates can be obtained via an affine profile approximation by polynomials, since there is no interference from the term $D^{2}u$ at these points. Along these lines, we will describe this fact in this section through the following result, which precisely constitutes the first step in an iterative process that we aim to establish in order to obtain such decay.
\begin{proposition}\label{compIII}
Let $u$ be a normalized viscosity solution of \eqref{1} with $f(0)=0$. Assume that $0\in \mathcal{Z}_{D^{2}u}$ and the structural conditions \(\bf (H1)-(H4)\) are valid. Given $\overline{\alpha}\in (0,\alpha)$, there exist $\eta>0$ and $\rho\in(0,1)$, depending only on $n$, $\lambda$, $\Lambda$, $\mu_{0}$, $\alpha$, $\overline{\alpha}$, $\|\beta\|_{C^{1,\alpha}(\overline{\mathrm{T}_{1}})}$, $\|\gamma\|_{C^{1,\alpha}(\overline{\mathrm{T}_{1}})}$ and $\|g\|_{C^{1,\alpha}(\overline{\mathrm{T}_{1}})}$ such that, if
\begin{eqnarray*}
\max\left\{[F]_{n,\alpha^{\prime}}, [f]_{n,\theta}\right\}\leq \eta
\end{eqnarray*}
then there exists an affine function $\ell(x)=\mathfrak{a}+\mathfrak{b}\cdot x$ with universally bounded coefficients, in the following sense
$$
|\mathfrak{a}|+|\mathfrak{b}|\leq \mathrm{C}\left(n,\lambda,\Lambda,\mu_{0},\alpha,\|\beta\|_{C^{1,\alpha}( \mathrm{T}_{1})},\|\gamma\|_{C^{1,\alpha}(\mathrm{T}_{1})},\|g\|_{C^{1,\alpha}(\mathrm{T}_{1})}\right),
$$
such that
$$
\sup_{\mathrm{B}^{+}_{\rho}}|u-\ell|\leq \rho^{2+\overline{\alpha}}.
$$
Moreover, the affine profile \(\ell\) satisfies
\begin{equation}\label{compatibilidade1}
\mathcal{B}(\mathfrak{b},\mathfrak{a},0)=g(0)
\end{equation}
and for each $i=1,\ldots,n-1$,
\begin{equation}\label{compatibilidade2}
\sum_{k=1}^{n}D_{i}\beta_{k}(0)\mathfrak{b}_{k}+D_{i}\gamma(0)\mathfrak{a}+\gamma(0)\mathfrak{b}_{i}=D_{i}g(0).
\end{equation}
Here, $\mathfrak{b}_{1},\ldots,\mathfrak{b}_{n}$ are the components of the vector $\mathfrak{b}$.
\end{proposition}

\begin{proof}
First, we set $\delta>0$, which we will determine \text{a posteriori}. By Lemma \eqref{approx},  we can consider $\mathfrak{h}$ as the viscosity solution to
\begin{eqnarray*}
\left\{
\begin{array}{rclcl}
\mathscr{G}(D^{2}\mathfrak{h})& = & 0 &\mbox{in}& \mathrm{B}^{+}_{\frac{7}{8}} \\
\mathcal{B}(D\mathfrak{h},\mathfrak{h},x) & = & g(x) &\mbox{on}& \mathrm{T}_{\frac{7}{8}},
\end{array}
\right.
\end{eqnarray*}
such that \(\mathscr{G}\in \mathbb{E}\), \(0\in Z_{D^{2}\mathfrak{h}}\) and
\begin{eqnarray}\label{estimate1lemma4.3.1}
\sup_{\mathrm{B}^{+}_{\frac{7}{8}}}|u-\mathfrak{h}|\leq \delta.
\end{eqnarray}
It follows from \(C^{2,\alpha}\) that $\mathfrak{h}\in C^{2,\alpha}(\overline{\mathrm{B}^{+}_{\frac{7}{16}} })$, and
\begin{eqnarray}\label{estimate2lemma4.3.1}
\|\mathfrak{h}\|_{C^{2,\alpha}\left(\overline{\mathrm{B}^{+}_{\frac{2}{3}}}\right)}\leq\mathrm{C}=\mathrm{C}\left(n,\lambda,\Lambda,\mu_{0},\alpha,\|\beta\|_{C^{1,\alpha}( \overline{\mathrm{T}_{1}})},\|\gamma\|_{C^{1,\alpha}(\overline{\mathrm{T}_{1}})},\ |g\|_{C^{1,\alpha}(\overline{\mathrm{T}_{1}})}\right).
\end{eqnarray}
In this context, define $\mathfrak{a}=\mathfrak{h}(0)$ and $\mathfrak{b}=D\mathfrak{h}(0)$. In this case, the first condition in \eqref{compatibilidade1} is immediate, since \(\mathfrak{h}\) satisfies pointwise
\begin{equation}\label{operadordeh}
\mathcal{B}(D\mathfrak{h}(x),\mathfrak{h}(x),x)=g(x)\,\, \text{ for any } x\in\overline{\mathrm{T}_{\frac{7}{16}}},
\end{equation}
in particular, when $x=0$ it follows that
\[
\mathfrak{B}(\mathfrak{b},\mathfrak{a},0)=g(0).
\]
For the second condition in \eqref{compatibilidade2}, it suffices to differentiate both sides of \eqref{operadordeh} along each of the $n-1$ directions and evaluate at the origin.
Hereafter, by \eqref{estimate2lemma4.3.1}, it follows that
\begin{eqnarray}\label{estimate3lemma4.3.1}
\sup_{\mathrm{B}^{+}_{r}}|\mathfrak{h}-\ell|\leq \mathrm{C}r^{2+\alpha}, \,\,\forall r\in \left(0,\frac{7}{16}\right).
\end{eqnarray}
Now, we can make the choices of $\rho$ and $\delta$ in such a way that
\begin{equation}\label{EqRadius_3}
  \rho \defeq \min\left\{\left(\frac{1}{2\mathrm{C}}\right)^{\frac{1}{\alpha-\overline{\alpha}}}, \frac{1}{2}\right\} \ \ \mbox{and } \ \ \delta \defeq \frac{1}{2}\rho^{2+\overline{\alpha}}.
\end{equation}
With such choices, we determine the constant $\eta>0$ from Lemma \eqref{approx}. Hence, the universal bound of the constants $\mathfrak{a}$ and $\mathfrak{b}$ follows directly from \eqref{estimate2lemma4.3.1}.

Finally, from \eqref{estimate1lemma4.3.1}, \eqref{EqRadius_3} and \eqref{estimate3lemma4.3.1}, we conclude that
\begin{eqnarray*}
\sup_{\mathrm{B}^{+}_{\rho}}|u-\ell|&\leq& \sup_{\mathrm{B}^{+}_{\rho}}|u-\mathfrak{h}|+\sup_{\mathrm{B}^{+}_{\rho}}|\mathfrak{h}-\ell|\leq \delta+\mathrm{C}\rho^{2+\alpha}\\
&\leq&\frac{1}{2}\rho^{2+\overline{\alpha}}+\left(\frac{1}{2\rho^{\alpha-\overline{\alpha }}}\right)\rho^{2+\alpha}=\rho^{2+\overline{\alpha}},
\end{eqnarray*}
which finishes the proof of the Lemma.
\end{proof}

Finally, we are in a position to address the main result of this section.
\begin{proof}[\bf Proof of Theorem \ref{Holderoptimalgradientestimate}]
Initially, we may assume, without loss of generality, that $g(0) = 0$ and $Dg(0) = 0$ (see \cite[Theorem 6.3]{LiZhang}). Furthermore, following the argument in \cite[Theorem 1]{ET15} and employing a suitable normalization, we may also suppose, again without loss of generality, that
$$
\|u\|_{L^{\infty}(\mathrm{B}^{+}_{1})}\leq 1,\  \max\{[F]_{n,\alpha^{\prime}},[f]_{n,\theta}\}\leq \eta,\ f(0)=0\,\,\, \text{and}\,\,\,  \|g\|_{C^{1,\alpha}(\overline {\mathrm{T}_{1}})}\leq 1,
$$
for $\eta>0$, coming from Lemma \ref{compIII}, when we choose $\overline{\alpha}=\sigma\in(0,\alpha)\cap (0,\theta]$. We assert that there exists a sequence of affine functions $(\ell_{j})_{j\geq 0}$, namely, $\ell_{j}(x)=\mathfrak{a}_{j}+\mathfrak{b}_{j}\cdot x$, such that for all \(j\geq 0\)
\begin{itemize}
\item [(i)]$\sup\limits_{\mathrm{B}^{+}_{\rho^{j}}}|u-\ell_{j}|\leq \rho^{j(2+\sigma)} \quad \forall\,\, j\in\mathbb{N}$;\label{estimate1theorem4.3.2}
\item[(ii)]$|\mathfrak{a}_{j+1}-\mathfrak{a}_{j}|+\rho^{j}|\mathfrak{b}_{j+1}-\mathfrak{b}_ {j}|\leq\mathrm{C}\rho^{j(2+\sigma)}$\label{estimate2theorem4.3.2}
\item[(iii)] $\mathcal{B}(\mathfrak{b}_{j},\mathfrak{a}_{j},0)=0$
\item[(iv)] For each \(1\leq i\leq n-1\)
$$
\displaystyle\sum_{k=1}^{n}D_{i}\beta_{k}(0)(\mathfrak{b}_{j})_{k}+D_{i}\gamma(0)\mathfrak{a}_{j}+\gamma(0)(\mathfrak{b}_{j})_{i}=0,
$$
\end{itemize}
where $(\mathfrak{b}_{j})_{1},\ldots,(\mathfrak{b}_{k})_{n}$ are the coordinates of the vector $\mathfrak{b}_{k}$, $\rho$ is the universal radius obtained from Lemma \ref{compIII} and $\mathrm{C}>0$ is a universal constant.
The statement will be proved by induction on $j$. The base case $j=0$ is immediate,by setting \(\ell_{0}=0\). 
Assuming that it holds for some $j\in\mathbb{N}$, we define the following auxiliary function
\begin{eqnarray*}
w_{j}(x) \defeq \frac{(u-\ell_{j})(\rho^{j}x)}{\rho^{j(2+\sigma)}}, 
\end{eqnarray*}
\(x\in\mathrm{B}^{+}_{1}\cup\mathrm{T}_{1}\). Clearly, by the induction hypothesis, it follows that \(w_{j}\) is a normalized function, that is, $\|w_{j}\|_{L^{\infty}(\mathrm{B}^{+}_{1})}\leq 1$. Additionally, $w_{j}$ solves
\begin{eqnarray*}
\left\{
\begin{array}{rclcl}
F_{j}(D^{2}w_{j},x) & = & f_{j}(x) &\mbox{in}& \mathrm{B}^{+}_{1} \\
\mathcal{B}_{j}(Dw_{j},w_{j},x) & = & g_{j}(x) &\mbox{on}& \mathrm{T}_{1},
\end{array}
\right.
\end{eqnarray*}
where
$$
\left\{
\begin{array}{rcl}
F_{j}(\mathrm{M},x) & \defeq & \rho^{-j\sigma}F\left(\rho^{j\sigma} \mathrm{M},\rho^{j}x\right) \\
f_j(x) & \defeq & \rho^{-j\sigma} f(\rho^{j}x)\\
\mathcal{B}_{j}(\vec{\xi},r,x)&\defeq&\beta_{j}(x)\cdot \vec{\xi}+\gamma_{j}(x)r\\
\beta_{j}(x) & \defeq & \beta(\rho^{j}x)\\
\gamma_{j}(x) & \defeq & \rho^{j}\gamma(\rho^{j}x)\\
g_{j}(x)& \defeq &\rho^{-j(1+\sigma)}( g(\rho^{j}x)-\beta(\rho^{j}x)\cdot \mathfrak{b}_{j}-\gamma(\rho^{j}x)\ell_{j}(\rho^{j}x)).
\end{array}
\right.
$$

Clearly, we see that $F_{j}$ is a $(\lambda, \Lambda)$-elliptic operator, and $F_{j}(0,x) = \rho^{-j\sigma} F(0,x) = 0$ for all $x \in \overline{\mathrm{B}^{+}_{1}}$. Moreover, from the definition of \([F]_{n,\alpha^{\prime}}\), we have
\begin{eqnarray*}
\intav{\mathrm{B}^{+}_{r}}|\Phi_{F_{j}}(x)|^{n}dx=\intav{\mathrm{B}^{+}_{ \rho^{j}r}}|\Phi_{F}(x)|^{n}dx\leq [F]_{n,\alpha^{\prime}}^{n}\rho^{jn\alpha'}
r^{n\alpha'}, \forall r\in (0,1).
\end{eqnarray*}
Thus, 
\[
[F_{j}]_{n,\alpha^{\prime}}\leq[F]_{n,\alpha^{\prime}}\leq \eta
\]
since \(\rho\in(0,1)\). Similarly, it follows by the definition of $f_{j}$ and \(f(0)=0\) that 
\[[f_{j}]_{n,\theta}\leq \rho^{j(\theta-\sigma)}[f]_{n,\theta}\leq \eta.
\]
Regarding the boundary data, one can verify that $\beta_{j}, \gamma_{j} \in C^{1,\alpha}(\overline{\mathrm{T}_{1}})$, satisfying the following estimates:
$$
\|\beta_{j}\|_{C^{1,\alpha}(\overline{\mathrm{T}_{1}})}\leq \|\beta\|_{C^{1,\alpha}(\overline{\mathrm{T}_{1}})}\,\,\, \text{and}\,\,\,\|\gamma_{j}\|_{C^{1,\alpha}(\overline{\mathrm{T}_{1}})}\leq \|\gamma\|_{C^{1,\alpha}(\overline{\mathrm{T}_{1}})}.
$$
Now, for the source term $g_{j}$ in the boundary condition, it is not immediate that it belongs to $C^{1,\alpha}$ or that its norm can be controlled. Initially, we establish bounds for each of the terms that contribute to its $C^{1,\alpha}$ norm:
\begin{itemize}
\item[(I)] \textbf{Control of the $L^{\infty}$-norm of $Dg_{j}$:} Indeed, for each natural number $i = 1, \ldots, n-1$, we can use item (iv) of the induction hypothesis to obtain the following estimate:
\begin{eqnarray}
|D_{i}g_{j}(x)|&\leq&\rho^{-j\sigma}\Bigg(|D_{i}g(\rho^{j}x)-D_{i}g(0)|+\left|\sum_{k=1}^{n}(D_{i}\beta_{k}(\rho^{j}x)-D_{i}\beta_{k}(0))(\mathfrak{b}_{j})_{k}\right|\nonumber\\
&+&|D_{i}\gamma(\rho^{j}x)-D_{i}\gamma(0)||\mathfrak{a}_{j}|+\rho^{j}|D_{i}\gamma(\rho^{j}x)||\mathfrak{b}_{j}|+|\gamma(\rho^{j}x)-\gamma(0)||\mathfrak{b}_{j}|\Bigg)\nonumber\\
&\leq&\rho^{j(\alpha-\sigma)}[D_{i}g]_{\alpha,\overline{\mathrm{T}_{1}}}+\rho^{j(\alpha-\sigma)}\mathrm{C}(n)[D_{i}\beta]_{\alpha,\overline{\mathrm{T}_{1}}}|\mathfrak{b}_{j}|+\rho^{j(\alpha-\sigma)}[D_{i}\gamma]_{\alpha,\overline{\mathrm{T}_{1}}}|\mathfrak{a}_{j}|\nonumber\\
&+&\|D_{i}\gamma\|_{L^{\infty}(\overline{\mathrm{T}_{1}})}\rho^{j(1-\sigma)}|\mathfrak{b}_{j}|+\rho^{j(\alpha-\sigma)}[\gamma]_{\alpha,\overline{\mathrm{T}_{1}}}|\mathfrak{a}_{j}|\nonumber\\
&\leq&\mathrm{C}(n,[D_{i}\beta]_{\alpha,\overline{\mathrm{T}_{1}}},\|\gamma\|_{C^{1,\alpha}(\overline{\mathrm{T}_{1}})},[D_{i}g]_{\alpha,\overline{\mathrm{T}_{1}}})(1+|\mathfrak{b}_{j}|+|\mathfrak{a}_{j}|),\label{estnorm}
\end{eqnarray}
for all $x\in\overline{\mathrm{T}_{1}}$, since $\alpha>\sigma$ and $\sigma<1$. Now, using the control over the coefficients (ii) in the induction hypothesis and recalling that $\mathfrak{b}_{0} = 0$ and $\mathfrak{a}_{0} = 0$, we obtain:
\begin{eqnarray*}
|\mathfrak{a}_{j}|&\leq&\sum_{k=0}^{j}|\mathfrak{a}_{k+1}-\mathfrak{a}_{k}|\leq \mathrm{C}\sum_{k=0}^{j}\rho^{k(2+\sigma)}\leq\frac{\mathrm{C}}{1-\rho^{2+\sigma}}=:c_{1}\label{controledoscoefaj}\\
|\mathfrak{b}_{j}|&\leq&\sum_{k=0}^{j}|\mathfrak{b}_{k+1}-\mathfrak{b}_{k}|\leq \mathrm{C}\sum_{k=0}^{j}\rho^{k(1+\sigma)}\leq \frac{\mathrm{C}}{1-\rho^{1+\sigma}}=:c_{2}\label{controledoscoefbj}.
\end{eqnarray*}
These estimates, combined in \eqref{estnorm}, guarantee control of the $L^{\infty}(\overline{\mathrm{T}_{1}})$ norm of the partial derivatives of $g_{j}$, and consequently of $Dg_{j}$.
\item[(II)] \textbf{Control of the $L^{\infty}$-norm of $g_{j}$:} Note that, by condition (iii) in the induction hypothesis, it follows that for the source term $g_{j}$ associated with the boundary equation: 
\begin{eqnarray}
g_{j}(0)=\rho^{-j(1+\sigma)}(g(0)-(\beta(0)\cdot \mathfrak{b}_{j}+\gamma(0)\mathfrak{a}_{j}))=0,
\end{eqnarray}
since $g(0) = 0$, combining the control of the gradient $Dg_{j}$ in the $L^{\infty}$-norm with the fact that $g_{j}(0) = 0$, we obtain control of the $L^{\infty}$-norm of $g_{j}$ via the Mean Value Inequality.
\item[(III)] \textbf{Control of the Hölder seminorm of the gradient of $g_{j}$:} To this end, similarly to the estimates in (I), we can see that
\begin{eqnarray*}[Dg_{j}]_{\alpha,\overline{\mathrm{T}_{1}}}&\leq& \rho^{j(\alpha-\sigma)}\big([Dg]_{\alpha,\overline{\mathrm{T}_{1}}}+\mathrm{c}(n)|\mathfrak{b}_{j}|\sum_{k=1}^{n}[D\beta_{k}]_{\alpha,\overline{\mathrm{T}_{1}}}\\&+&[D\gamma]_{\alpha,\overline{\mathrm{T}_{1}}}\|\ell\|_{L^{\infty}(\overline{\mathrm{T}_{\rho^{j}}})}+\|\gamma\|_{L^{\infty}(\overline{\mathrm{T}_{1}})}|\mathfrak{b}_{j}|\big)\\
&\leq& \mathfrak{C}(n,c_{1},c_{2},\|\beta\|_{C^{1,\alpha}(\overline{\mathrm{T}_{1}})},\|\gamma\|_{C^{1,\alpha}(\overline{\mathrm{T}_{1}})},\|g\|_{C^{1,\alpha}(\overline{\mathrm{T}_{1}})}),
\end{eqnarray*}
where we again use that $\alpha > \sigma$ and the estimates \eqref{controledoscoefaj} and \eqref{controledoscoefbj}, which imply, for example, that 
$\|\ell_{j}\|_{L^{\infty}(\overline{\mathrm{T}_{\rho^{j}}})} \leq \|\ell_{j}\|_{L^{\infty}(\overline{\mathrm{T}_{1}})} \leq c_{1} + c_{2}$.
\end{itemize} 
Therefore, by (I), (II), and (III), we can conclude that $g_{j} \in C^{1,\alpha}(\overline{\mathrm{T}_{1}})$ with the following estimate:
\begin{equation*}
\|g_{j}\|_{C^{1,\alpha}(\overline{\mathrm{T}_{1}})}\leq \mathrm{C}_{1}(n,c_{1},c_{2},\|\beta\|_{C^{1,\alpha}(\overline{\mathrm{T}_{1}})},\|\gamma\|_{C^{1,\alpha}(\overline{\mathrm{T}_{1}})},\|g\|_{C^{1,\alpha}(\overline{\mathrm{T}_{1}})}).
\end{equation*}
Thus, $w_{j}$ fulfills all the conditions of Proposition \ref{compIII}. Consequently, this allows us to ensure the existence of an affine function $\bar{\ell}(x) = \bar{\mathfrak{a}} + \bar{\mathfrak{b}} \cdot x$ such that
\begin{eqnarray}\label{estimate3theorem4.3.2}
\sup_{\mathrm{B}^{+}_{\rho}}|w_{j}-\bar{\ell}|\leq \rho^{2+\sigma},
\end{eqnarray}
where the coefficients $\bar{\mathfrak{a}}$ and $\bar{\mathfrak{b}}$ are universally bounded and satisfy the following conditions with respect to the oblique operator $\mathcal{B}_{j}$:
\begin{equation}\label{condobliquaBj}
\mathcal{B}_{j}(\bar{\mathfrak{b}},\bar{\mathfrak{a}},0)=g_{j}(0)=0    
\end{equation}
and for each $i=1,\ldots,n-1$,
\begin{equation}\label{conddaderivadadeBj}
\sum_{k=1}^{n}D_{i}(\beta_{j})_{k}(0)\bar{\mathfrak{b}}_{k}+D_{i}\gamma_{j}(0)\bar{\mathfrak{a}}+\gamma(0)\bar{\mathfrak{b}}_{i}=D_{i}g_{j}(0).
\end{equation}
Now, we can define the affine profile \(\ell_{j+1}(x)=\mathfrak{a}_{j+1}+\mathfrak{b}_{j+1}\cdot x\), where
$$
\mathfrak{a}_{j+1} \defeq \mathfrak{a}_{j}+\rho^{j(2+\sigma)}\bar{\mathfrak{a}} \quad  \text{and} \quad  \mathfrak{b}_{j+1} \defeq \mathfrak{b}_{j}+\rho^{ j(1+\sigma)}\bar{\mathfrak{b}}.
$$
By the conditions on the coefficients \(\bar{\mathfrak{a}}\) and \(\bar{\mathfrak{b}}\) we see  that
\begin{eqnarray*}
|\mathfrak{a}_{j+1}-\mathfrak{a}_{j}|+\rho^{j}|\mathfrak{b}_{j+1}-\mathfrak{b}_{j}|\leq \rho^{j(2+\sigma)}(|\bar{\mathfrak{a}}|+|\bar{\mathfrak{b}}|)\leq \mathrm{C}(\text{``universal"})\rho^{j(2+\sigma)}
\end{eqnarray*}
and by the estimates \eqref{estimate3theorem4.3.2} we have that,
\begin{eqnarray*}
\sup_{\mathrm{B}^{+}_{\rho^{j+1}}}|u-\ell_{j+1}|\leq \rho^{(j+1)(2 +\sigma)}.
\end{eqnarray*}
To complete the induction argument, it remains to verify conditions (iii) and (iv) for $j+1$. Condition (iii) follows immediately by using the fact that it holds for $j$ and \eqref{condobliquaBj}. We now turn to condition (iv). By exploiting the linearity of the oblique operator with respect to each of its arguments, we obtain, for every 
$1\leq i\leq n-1$,
\begin{eqnarray*}
\sum_{k=1}^{n}D_{i}\beta_{k}(0)\mathfrak{b}_{k+1}+D_{i}\gamma(0)\mathfrak{a}_{k+1}+\gamma(0)(\mathfrak{b}_{k+1})_{i}&=&\sum_{k=1}^{n}D_{i}\beta_{k}(0)(\mathfrak{b}_{j})_{k}+\rho^{j(1+\sigma)}\sum_{k=1}^{n}D_{i}\beta_{k}(0)\bar{\mathfrak{b}}_{k}\\
&+&D_{i}\gamma(0)\mathfrak{a}_{k}+\rho^{j(2+\sigma)}D_{i}\gamma(0)\bar{\mathfrak{a}}+\gamma(0)(\mathfrak{b}_{k})_{i}\\
&+&\rho^{j(1+\sigma)}\gamma(0)\bar{\mathfrak{b}}_{i}\\
&=&\sum_{k=1}^{n}D_{i}\beta_{k}(0)(\mathfrak{b}_{j})_{k}+D_{i}\gamma(0)\mathfrak{a}_{j}+\gamma(0)(\mathfrak{b}_{j})_{i}\\
&+&\rho^{j\sigma}\Bigg(\sum_{k=1}^{n}D_{i}(\beta_{j})_{k}(0)\bar{\mathfrak{b}}_{k}+D_{i}\gamma_{j}(0)\bar{\mathfrak{a}}\\
&+&\gamma_{j}(0)\bar{\mathfrak{b}}_{i}\Bigg)\stackrel{\eqref{conddaderivadadeBj}}{=}\rho^{j\sigma}D_{i}g_{j}(0)\\
&=&0,
\end{eqnarray*}
where, in the last equality, we use condition (iii) of the induction hypothesis and the fact that $D_{i}g(0) = 0$ for every $i \in \{1, \ldots, n-1\}$. This completes the proof for the case $j+1$.

The condition (i) on the control of the coefficients implies that the sequences $(\mathfrak{a}_{j})_{j\in\mathbb{N}}$ and $(\mathfrak{b}_{j})_{j\in\mathbb{N}}$ are Cauchy sequences and therefore converge to $\mathfrak{a} \in \mathbb{R}$ and $\mathfrak{b} \in \mathbb{R}^{n}$, respectively, with the following rate of convergence
\begin{eqnarray}\label{estimate4theorem4.3.2}
|\mathfrak{a}-\mathfrak{a}_{j}|\leq \frac{\mathrm{C}}{1-\rho^{2+\sigma}}\rho^{j(2+\sigma)} \ \ \ \text{and} \ \ \ |\mathfrak{b}-\mathfrak{b}_{j}|\leq \frac{\mathrm{C}}{1-\rho^{1+\sigma}}\rho^{j(1+\sigma)}.
\end{eqnarray}

Finally, given a number $r\in(0,\rho)$, we can choose $j\in\mathbb{N}$ such that $\rho^{j+1}<r\leq\rho^{j}$. Using the estimates (i) and \eqref{estimate4theorem4.3.2}, we can conclude the following estimate
\begin{eqnarray}\label{estimate5theorem4.3.2}
\sup_{x\in \mathrm{B}^{+}_{r}}|u(x)-\mathfrak{a}-\mathfrak{b}\cdot x|&\leq& \sup_{\mathrm{B}^{+}_{r}}|u-\ell_{j}|+|\mathfrak{a}-\mathfrak{a}_{j}|+\sup_{x\in \mathrm{B}^{+}_{r}}|(\mathfrak{b}_{j}-\mathfrak{b})\cdot x|\nonumber\\
&\leq&\sup_{\mathrm{B}^{+}_{\rho^{j}}}|u-\ell_{j}|+\frac{\mathrm{C}}{1-\rho^{2+\sigma}}\rho^{j(2+\sigma)}+\frac{\mathrm{C}}{1-\rho^{1+\sigma}}\rho^{j(1+\sigma)}r\nonumber\\
&\leq& \left(1+\frac{\mathrm{C}}{1-\rho^{2+\sigma}}+\frac{\mathrm{C}}{1-\rho^{1+\sigma}}\right)\rho^{j(2+\sigma)}\nonumber\\
&\leq&\mathrm{C}'r^{2+\sigma},
\end{eqnarray}
where \(\mathrm{C}'=\rho^{-(2+\sigma)}(1+2\mathrm{C}(1-\rho^{1+\sigma})^{-1})\). Moreover, note that $\mathfrak{a}=u(0)$ and $\mathfrak{b}=Du(0)$. Consequently, from \eqref{estimate5theorem4.3.2}, it follows that $u \in C^{2,\sigma}$ at the origin, and the desired estimate holds.
\end{proof}

\subsection*{Acknowledgments}

The author is deeply grateful to the anonymous referees for their invaluable suggestions and insightful comments, which significantly improved the presentation of this manuscript. This work was supported by FAPESP-Brazil under Grant No.~2023/18447-3.

\subsection*{Declarations}

\subsection*{Conflict of interest}
The author declares that there is no conflict of interest.

\subsection*{Data availability statement}
Data availability is not applicable to this article, as no datasets were generated or analyzed during the current study.


\begin{thebibliography}{20}
	
	\bibitem{ART15}
	D. J. Araújo, G. C. Ricarte, and E. V. Teixeira,
	\textit{Geometric gradient estimates for solutions to degenerate elliptic equations},
	Calc. Var. Partial Differential Equations \textbf{53} (2015), no.~3--4, 605--625.
	
    \bibitem{ART17}
    D.~J. Ara\'ujo, G.~C. Ricarte and E.~V.~ Teixeira, \textit{Singularly perturbed equations of degenerate type}, Ann. Inst. H. Poincar\'e{} C Anal. Non Lin\'eaire {\bf 34} (2017), no.~3, 655--678.

	\bibitem{BSR}
	J. S. Bessa, J. V. da Silva, and G. C. Ricarte,
	\textit{Universal regularity estimates for solutions to fully nonlinear elliptic equations with oblique boundary data},
	arXiv preprint arXiv:2402.17899.
	
	\bibitem{BRS}
	J. da S. Bessa, G. C. Ricarte, and P. H. C. Silva,
	\textit{Optimal gradient regularity to degenerate fully nonlinear elliptic models with oblique boundary condition},
	Nonlinear Anal. \textbf{262} (2026), Paper No. 113919, 16 pp.
	
    \bibitem{BKO} 
    S. S., Byun, H. Kim, and J. Oh.
    \textit{$C^{1,\alpha}$ regularity for degenerate fully nonlinear elliptic equations with oblique conditions on $C^{1}$ domains}, Cal. Var. 64, 174 (2025).
    
    \bibitem{BS25}
    E.~C. Bezerra~J\'unior and J.~V. da~Silva, \textit{Global Lipschitz estimates for fully non-linear singular perturbation problems with non-homogeneous degeneracy}, J. Differential Equations {\bf 428} (2025), 623--653.
        	
	\bibitem{CC}
	L. A. Caffarelli and X. Cabr\' e,
	\textit{Fully Nonlinear Elliptic Equations},
	Amer. Math. Soc. Colloq. Publ., vol. 43, American Mathematical Society, Providence, RI, 1995.
	
	\bibitem{CCKS}
	L. A. Caffarelli, M. G. Crandall, M. Kocan, and A. \'{S}wi\c{e}ch,
	\textit{On viscosity solutions of fully nonlinear equations with measurable ingredients},
	Comm. Pure Appl. Math. \textbf{49} (1996), no.~4, 365--397.
	
	\bibitem{SJR21}
	J. V. da Silva, R. A. Leitão Júnior, and G. C. Ricarte,
	\textit{Geometric regularity estimates for fully nonlinear elliptic equations with free boundaries},
	Math. Nachr. \textbf{294} (2021), no.~1, 38--55.
	
	\bibitem{SR20}
	J.~V. da~Silva and G.~C. Ricarte, \textit{Geometric gradient estimates for fully nonlinear models with non-homogeneous degeneracy and applications}, Calc. Var. Partial Differential Equations {\bf 59} (2020), no.~5, Paper No. 161, 33 pp.
	
	\bibitem{EFH}
	P. A. Ernst, S. Franceschi, and D. Huang,
	\textit{Escape and absorption probabilities for obliquely reflected Brownian motion in a quadrant},
	Stochastic Process. Appl. \textbf{142} (2021), 634--670.
	
	\bibitem{Finn}
	R. Finn,
	\textit{Capillary surface interfaces},
	Notices Amer. Math. Soc. \textbf{46} (1999), 770--781.
	
	\bibitem{FinnLuli}
	R. Finn and G. K. Luli,
	\textit{On the Capillary Problem for Compressible Fluids},
	J. Math. Fluid Mech. \textbf{9} (2007), 87--103.
	
	\bibitem{Fran}
	S. Franceschi,
	\textit{Green’s Functions with Oblique Neumann Boundary Conditions in the Quadrant},
	J. Theoret. Probab. \textbf{34} (2021), 1775--1810.
	
	\bibitem{LiZhang}
	D. Li and K. Zhang,
	\textit{Regularity for fully nonlinear elliptic equations with oblique boundary conditions},
	Arch. Ration. Mech. Anal. \textbf{228} (2018), no.~3, 923--967.
	
	\bibitem{LianZhang}
	Y. Lian and K. Zhang,
	\textit{Boundary pointwise regularity and applications to the regularity of free boundaries},
	Calc. Var. Partial Differential Equations \textbf{62} (2023), no.~8, Paper No. 230, 32 pp.
	
	\bibitem{Lieberman}
	G. M. Lieberman,
	\textit{Oblique derivative problems for elliptic equations},
	World Scientific Publishing, Hackensack, NJ, 2013.
	
	\bibitem{MaPaVi}
	A. Maugeri, D. K. Palagachev, and C. Vitanza,
	\textit{A singular boundary value problem for uniformly elliptic operators},
	J. Math. Anal. Appl. \textbf{263} (2001), no.~1, 33--48.
	
	\bibitem{N25}
	T. M. Nascimento,
	\textit{Schauder-type estimates for fully nonlinear degenerate elliptic equations},
	J. Funct. Anal. \textbf{289} (2025), no.~1, Paper No. 110900, 23 pp.
	
	\bibitem{RW}
	M. I. Reiman and R. J. Williams,
	\textit{A boundary property of semimartingale reflecting Brownian motions},
	Probab. Theory Related Fields \textbf{77} (1988), 87--97.
	
	\bibitem{ET15}
	E. V. Teixeira,
	\textit{Hessian continuity at degenerate points in nonvariational elliptic problems},
	Int. Math. Res. Not. IMRN \textbf{2015}, no.~16, 6893--6906.
	
    \bibitem{ET16}
    E.~V. Teixeira, Geometric regularity estimates for elliptic equations, in {\it Mathematical Congress of the Americas}, 185--201, Contemp. Math., 656, Amer. Math. Soc., Providence, RI, 2016.
    
    \bibitem{ET18}
    E.~V. Teixeira, \textit{Nonlinear elliptic equations with mixed singularities}, Potential Anal. {\bf 48} (2018), no.~3, 325--335.
    	

\end{thebibliography}
\end{document}